\documentclass[12pt,reqno]{amsart}
\usepackage{amsmath, amssymb, amsthm}
\usepackage[hidelinks]{hyperref}
\usepackage{geometry}
\usepackage{enumitem}
\usepackage{xcolor}
\numberwithin{equation}{section}
\usepackage{mathrsfs}
\usepackage{booktabs}
\newtheorem{theorem}{Theorem}[section]
\newtheorem{lemma}[theorem]{Lemma}
\newtheorem{proposition}[theorem]{Proposition}

\theoremstyle{definition}
\newtheorem{definition}[theorem]{Definition}
\newtheorem{example}[theorem]{Example}
\newtheorem{exercise}[theorem]{Exercise}

\newtheorem{question}[theorem]{Question}
\newcommand{\F}{\mathcal F}
\newcommand{\Z}{\mathbb Z}

\newcommand{\pos}{\mathbb Z_{>0}}
\title[When Undergraduates Become Discoverers]{When Undergraduates Become Discoverers:\\ Finite Reduction, MSTD Sets, and Fibonacci Numbers}
\author{H\`ung Vi\d{\^e}t Chu}
\address{Department of Mathematics, Washington and Lee University, Lexington, VA 24450, USA}

\subjclass[2020]{11B13 (primary); 11B39, 11B37 (secondary)}
\keywords{MSTD sets, Fibonacci numbers, lacunary sequences}

\begin{document}
\begin{abstract}
No finite set consisting entirely of Fibonacci numbers has more sums than differences (MSTD). Should we stop our investigation here? When a desired mathematical condition cannot be met, we often seek alternatives.

The purpose of this paper is threefold. First, we demonstrate how undergraduate students can formulate research-level questions, an increasingly important skill in the age of artificial intelligence. Using MSTD sets as a case study, we ask: \textit{How close can we get?} This motivates two notions of discrepancy: absolute discrepancy, measured by the number of non-Fibonacci elements in an MSTD set, and relative discrepancy, measured by their proportion. Second, given the increasing power and accessibility of computational tools, we familiarize students with finite reduction arguments, which transform infinitely many possibilities into finite searches amenable to computational verification. Third, we establish new mathematical results: the minimum number of non-Fibonacci integers in an MSTD set is three, and the proportion of Fibonacci elements cannot approach one as the cardinality tends to infinity.
\end{abstract}
\maketitle
\tableofcontents

\section{Introduction and motivation}
Let $A$ be a nonempty finite set of integers. Its \emph{sumset} and \emph{difference set} are
$$A+A\ :=\ \{a+b:a,b\in A\},\qquad A-A\ :=\ \{a-b:a,b\in A\}.$$
We call $A$ \emph{sum-dominant}, or an MSTD (more sums than differences) set, if $|A+A|>|A-A|$. It is \emph{balanced} if these cardinalities are equal, and \emph{difference-dominant} if $|A+A|<|A-A|$.

Why should sum-dominant sets exist? The problem goes back at least to the work of Marica \cite{Marica} on a conjecture of Conway; Ruzsa \cite{Ruzsa} later developed probabilistic methods for comparing sumsets and difference sets. For two distinct elements $a,b$, commutativity gives only one sum $a+b$, but subtraction gives two differences $a-b$ and $b-a$. If $|A|=m$, the naive upper bounds are
\begin{equation}\label{eq:trivial}
 |A+A|\ \le\ \binom{m}{2} + m,\qquad |A-A|\ \le\  2\binom m2+1.
\end{equation}
For large $m$, the second upper bound is nearly twice the first. Of course, these are only upper bounds: different pairs may produce the same integer. It is the pattern of these coincidences that makes MSTD sets possible.

\begin{example}\label{ex:heg}
The set $H=\{0,2,3,4,7,11,12,14\}$ is sum-dominant. Indeed,
$$H+H\ =\ ([0,28]\cap\Z)\backslash\{1,20,27\},\qquad
 H-H\ =\ ([-14,14]\cap\Z)\backslash\{-13,-6,6,13\}.$$
Thus, $|H+H|=26$ and $|H-H|=25$. (Here and below, interval notation for integer sets is interpreted by intersecting with $\Z$.)
\end{example}
Translation and multiplication by a nonzero integer preserve both cardinalities: if $A'=dA+t$, then $A'+A'=d(A+A)+2t$ and $A'-A'=d(A-A)$. Hegarty \cite{Hegarty} proved that no MSTD set has fewer than eight elements, and that, up to affine equivalence, $H$ is the unique eight-element example. Nathanson \cite{Nathanson} and Hegarty \cite{Hegarty} developed explicit constructions of sum-dominant sets. A useful starting point is that a symmetric set, one satisfying $A=c-A$ for some integer $c$, is balanced: $A+A=c+(A-A)$. Perturbing a symmetric set can break that balance. Another important construction principle exploits the two ends (or \emph{fringes}) of a set, while keeping most intermediate sums and differences present. Miller, Orosz, and Scheinerman \cite{MOS} constructed large explicit families using this principle; Zhao \cite{ZhaoBallot} improved the size of such a family using bidirectional ballot sequences. For a broader introduction to constructions, probabilistic models, and generalizations, we recommend the survey of Iyer, Lazarev, Miller, and Zhang \cite{Survey}.

One might expect MSTD sets to become negligible among subsets of long intervals. Martin and O'Bryant \cite{MartinOBryant} proved otherwise: a positive proportion of subsets of $\{0,\ldots,n\}$ are MSTD as $n$ grows. Zhao \cite{Zhao} strengthened this result by proving the existence of a positive limiting density. More precisely, if
$$p_n\ :=\ 2^{-(n+1)}\#\{A\subseteq\{0,\ldots,n\}:|A+A|>|A-A|\},$$
then $\lim_{n\to\infty}p_n=c>4.28\cdot 10^{-4}$. The limit is small, but strictly positive. The distinction between a small probability and a probability tending to zero is important.

The choice of probability model matters as well. Hegarty and Miller \cite{HM} showed that if the inclusion probability tends to zero (with each integer chosen independently), the sparse random model behaves quite differently from the uniform model: difference dominance prevails in the nontrivial growing-cardinality regime. Lazarev, Miller, and O'Bryant \cite{LMO} studied the distribution of missing sums, and Chu et al.\ \cite{Missing} extended that investigation to more general inclusion probabilities and correlated sumsets. Recent work of He, Daniewski, and Miller \cite{Markov} considers a Markov-chain model of inclusion. These studies concern how a set is sampled, rather than how many of its elements belong to a prescribed sequence.

There are many other ways to modify the original question. For nonnegative integers $s,d$ with $s+d>0$, write $sA-dA$ for the set of sums of $s$ elements of $A$ minus $d$ elements of $A$, with repetitions permitted. Iyer et al.\ \cite{Generalized} and Asada et al.\ \cite{Fringe} investigated comparisons of $|sA-dA|$ and $|\sigma A-\delta A|$ when $s+d=\sigma+\delta$. Other examples of question formulation are the study of MSTD sets hidden by interior blocks \cite{Interior} and partitions into MSTD subsets \cite{Partitions}. Such variations illustrate the theme of this article: one can often generate a research problem by modifying the setting or the quantity being compared.

The situation changes dramatically if the ambient set is the set of Fibonacci numbers. Let $F_0=0$, $F_1=1$, and $F_{n+2}=F_{n+1}+F_n$ for $n\ge 0$. Write $\F=\{0,1,2,3,5,8,\ldots\}$, with the repeated value $1$ included only once. We also write $f_i=F_{i+1}$ for $i\ge1$, so that $f_1=1,f_2=2,f_3=3,\ldots$ is the list of distinct positive Fibonacci numbers. Chu et al.\ \cite{ChuEtAl} proved the following result.
\begin{theorem}[{\cite[Corollary 2]{ChuEtAl}}]\label{thm:known}
No finite subset of $\F$ is sum-dominant.
\end{theorem}
The same paper \cite{ChuEtAl} studies growth conditions ensuring that a sequence has no MSTD subsets or at most finitely many, and contrasts this with the existence of infinitely many MSTD subsets of the primes. In subsequent work, Chu \cite[Theorem 3 and Example 4]{Chu2019} studied the effect of adjoining arbitrary integers to sets drawn from rapidly growing sequences; in particular, that work rules out sum dominance for a set of 13 Fibonacci numbers together with one arbitrary integer. What should we do after learning a nonexistence theorem? One productive response is to ask: \emph{If the desired object does not exist, how close can we get?} 

Having taught a range of undergraduate mathematics courses, from introductory to advanced levels, the author has sought to instill in students the idea that a negative answer need not bring a mathematical investigation to an end. This principle appears repeatedly throughout the undergraduate mathematics curriculum. In calculus, when a sufficiently smooth function is not a polynomial, we may approximate it by a Taylor polynomial; in linear algebra, when a system of linear equations is inconsistent, we may seek a least-squares solution instead; and in real analysis, when a function is not Riemann integrable, it may still be Lebesgue integrable. In each of these situations, rather than closing the book on the original problem, mathematicians ask follow-up questions, relax restrictions, or seek alternative solutions. Pursuing such questions not only opens up new avenues of investigation but also deepens our understanding of the original problem.

For an MSTD set $A$, there are at least two natural ways to quantify how close $A$ is to consisting entirely of Fibonacci numbers:
$$\underbrace{|A\backslash\F|}_{\text{absolute discrepancy}},\qquad
 \underbrace{\frac{|A\backslash\F|}{|A|}}_{\text{relative discrepancy}}.$$
The first leads us to minimize the number of exceptions, which we call \emph{wildcards}. We show that three wildcards suffice and, through a computer-assisted argument, that fewer cannot suffice. This investigation introduces the technique of finite reduction, in which we identify suitable \emph{restrictions} and \emph{invariants} to reduce infinitely many possibilities to finitely many representative configurations that can be examined computationally.
\begin{theorem}\label{thm:wild}
There exists an MSTD set containing exactly three non-Fibonacci numbers, whereas no finite set of integers containing fewer than three non-Fibonacci numbers is MSTD.
\end{theorem}
The second leads us to ask whether the fraction of Fibonacci elements can approach one as the cardinality of an MSTD set grows. These are genuinely different problems: minimizing an absolute discrepancy need not minimize a relative discrepancy.
\begin{theorem}\label{thm:elementary}
For every sequence of MSTD sets $(A_n)_{n=1}^\infty$ with $|A_n|\to\infty$,
$$\liminf_{n\to\infty}\frac{|A_n\backslash \F|}{|A_n|}\ \ge\ 1-\alpha_0\ =\ 0.403031716\ldots,$$
where $\alpha_0$ is the unique root in $(0,1)$ of $\alpha^2(2-\alpha)=1/2$.
\end{theorem}

Sections \ref{sec:absolute} and \ref{sec:relative} address absolute and relative discrepancy, respectively. In Section~\ref{sec:absolute}, we first outline the general strategy of finite reduction and then illustrate its application to the study of MSTD sets involving Fibonacci numbers. In Section \ref{sec:relative},  we first establish a lower bound of $1-1/\sqrt{2}$ using elementary  counting arguments and then improve it to the one in Theorem \ref{thm:elementary} through a more refined counting argument.  The main text uses elementary counting, Fibonacci identities, and the Cauchy-Schwarz inequality; the technical results are placed in Appendices \ref{app:certificate} and \ref{twobounds}.

The primary goal of this paper is to encourage undergraduate students to become independent mathematical explorers. In the age of artificial intelligence, tools can help generate examples, carry out computations, and propose arguments with remarkable speed. The ability to pose a meaningful question, recognize which features of a problem matter, and critically verify an argument is therefore increasingly important. A student need not wait until learning advanced mathematics to begin practicing these skills.

We demonstrate how research-level questions arise naturally from MSTD sets. Our aim is not simply to provide answers, but to make visible the choices that lead to the questions themselves: relax an impossible requirement, quantify the relaxation in different ways, improve a bound, and finally ask which hypotheses of a proof are truly essential. We also leave several questions for readers to investigate. 

\section*{Declaration of generative AI use}
The author conceived the project, formulated the original research questions, and designed the structure and pedagogical direction of the paper. OpenAI's ChatGPT \cite{ChatGPT} was used as a research and writing aid to develop mathematical arguments, prepare and revise the manuscript drafts through an iterative process under the author's guidance, and assist with identifying relevant references. The author independently verified every AI-assisted argument, critically reviewed and revised the generated material, improved the exposition, and takes full responsibility for the content of the paper.

\section{Absolute discrepancy: how many wildcards?}\label{sec:absolute}
Theorem \ref{thm:known} motivates a natural question: What is the minimum number of non-Fibonacci integers that must be added to a finite set of Fibonacci numbers to obtain an MSTD set? More generally, for $S\subseteq\Z$, define
$$w(S)\ =\ \min\{|A\backslash S|\,:\, A\subseteq\Z\text{ is finite and MSTD}\}.$$
This minimum exists since MSTD sets exist, and it is at most eight by Example~\ref{ex:heg}. Theorem~\ref{thm:known} says $w(\F)\ge 1$. An obvious first step is to look for an upper bound.

\begin{example}\label{ex:three}
Translate $H$ by one to obtain
$$A\ =\ \{\underbrace{1,3,5,8,13}_{\text{Fibonacci}},\underbrace{4,12,15}_{\text{wildcards}}\}.$$
Since translation preserves sum dominance, $A$ is MSTD. Thus $w(\F)\le3$.
\end{example}

Throughout the remainder of the paper, unless otherwise specified, we let $B$ denote a finite set of Fibonacci numbers and $A$ an MSTD set obtained by adjoining wildcards to $B$. Our goal is to determine under what conditions
$A$ is MSTD.

Finding a witness is easier than proving none with fewer wildcards exists. In particular, checking the first million Fibonacci numbers would not by itself rule out a counterexample involving larger numbers. We need to turn an infinite search into a finite one.

\subsection{Finite reduction} Two useful ingredients in a finite reduction argument are \emph{restrictions} and \emph{invariants}. Restrictions often arise from necessary conditions imposed by a desired property of the mathematical objects under investigation. They allow us to eliminate configurations that cannot satisfy the desired property. Invariants, on the other hand, are quantities or properties that remain unchanged under suitable transformations. By identifying such invariants, we may replace infinitely many configurations with finitely many representative ones without affecting the property under investigation. Here is a simple example of restrictions and invariants.

\begin{example}
Suppose that we wish to classify all three-element sets $A\subseteq\mathbb{Z}$ satisfying $|A+A|\le 5$. At first, there are infinitely many such sets to consider. However, since the cardinality of the sumset is invariant
under translation, we may assume that
$$A\ =\ \{0,a,b\},\qquad 0<a<b.$$

The potentially distinct sums are
$$0,\ a,\ b,\ 2a,\ a+b,\ 2b.$$
The restriction $|A+A|\le 5$ forces at least two of these sums to coincide. By the ordering of the elements, the only possible coincidence is $b=2a$. Thus, $A=\{0,a,2a\}$. Since the cardinality of the sumset is also invariant under multiplication by a nonzero rational number, we may normalize $a$ to $1$. Consequently, every such set is affinely equivalent to $\{0,1,2\}$. We have reduced infinitely many configurations to a single representative.
\end{example}

Returning to our problem, the next three subsections develop two restrictions and one invariant. The two 
restrictions arise from the MSTD property, while the invariant concerns the preservation of additive relations 
under suitable shifts of Fibonacci indices. Underlying all three is a fundamental feature of the Fibonacci 
sequence: its rapid growth and consequent sparseness.

\subsection{The first restriction: A sharp lower bound for the deficit} The \emph{deficit} of a set $B$ is given by
$$\Delta(B)\ =\ |B-B|-|B+B|.$$
Adding $r$ new elements to a $k$-element set introduces at most 
$$rk+\binom{r}{2} + r\ =\ rk + \binom{r+1}{2}$$ new sums and cannot remove differences, 
where  $rk$ accounts for the interactions between the newly added elements and the existing ones, while $\binom{r}{2} + r$ accounts for the interactions among the $r$ elements themselves. 
In particular,
\begin{equation}\label{eq:add}
 \Delta(B\cup W)\ \ge\ \Delta(B)-rk-\binom{r+1}{2}, \qquad B\cap W=\emptyset, |B| = k, |W| = r.
\end{equation}
The following estimate makes this observation useful. The idea of comparing the initial deficit with the maximum number of new sums is closely related to \cite[Theorem 3]{Chu2019}; here the particular Fibonacci identities yield a sharp quadratic estimate that reduces the number of elements in the original set of Fibonacci numbers to a very small range.
\begin{lemma}\label{lem:deficit}
If $B\subseteq\F$ and $|B|=k\ge6$, then
$$\Delta(B)\ \ge\ \frac{(k-3)(k-4)}2.$$
If $0\notin B$, then the stronger bound $\Delta(B)\ge(k-2)(k-3)/2$ holds.
\end{lemma}

Before proving Lemma \ref{lem:deficit}, let us explain why the lemma is useful. The lower bound on $\Delta(B)$ grows quadratically with $k$, whereas, by \eqref{eq:add}, adding a fixed number of wildcards introduces at most linearly many new sums in $k$. Therefore, if our original set of Fibonacci numbers is sufficiently large, adding one or two wildcards cannot compensate for the existing deficit. This observation allows us to restrict our attention to sets of relatively small cardinalities.

The proof of Lemma~\ref{lem:deficit} relies on the fact that every positive integer has at most two unordered representations as a sum of two Fibonacci numbers and at most three representations as a difference of two Fibonacci numbers. All possible representations are classified in the following lemmas. 

\begin{lemma}\label{lem:coincidences}
The only equalities between sums arising from distinct unordered pairs of Fibonacci numbers are
\begin{align*}
    0+f_{i+2}&\ =\ f_i+f_{i+1}, \qquad i\ge1,\\
    2f_i&\ =\ f_{i-2}+f_{i+1}, \qquad i\ge3,\\
    2f_1&\ =\ 0+f_2,\\
    2f_2&\ =\ f_1+f_3.
\end{align*}
In particular, every positive integer has at most two unordered representations as a sum of two Fibonacci numbers.
\end{lemma}

\begin{proof}
By Zeckendorf's theorem \cite{Zeckendorf}, every positive integer has a unique representation as a sum of distinct,
nonconsecutive positive Fibonacci numbers.

There are four types of sums to consider:
\begin{itemize}
    \item $0+f_i, \qquad i\ge 1$;
    \item $f_i+f_{i+1}, \qquad i\ge 1$;
    \item $f_i+f_j, \qquad j\ge i+2$;
    \item $2f_i, \qquad i\ge 1$.
\end{itemize}
The first two types reduce to single Fibonacci numbers, while the third type is already a Zeckendorf representation.
The fourth type, except for when $i = 1$, reduces to a Zeckendorf representation using the identities in the statement of the lemma. 

By the uniqueness of Zeckendorf representations, a sum whose representation consists of a single Fibonacci number cannot equal a sum whose representation consists of two distinct, nonconsecutive Fibonacci numbers. Thus, the only possible coincidences among the first three types are between the first and second types, namely,
$$0+f_{i+2}\ =\ f_i+f_{i+1}.$$
Moreover, no two distinct pairs within the third type produce the same sum.

It remains to consider the fourth type. Since $(f_i)$ is strictly increasing, the sums $2f_i$ are pairwise distinct.
For $i=1$, the Zeckendorf representation of $2f_1$ consists of the single term $f_2$, giving $2f_1=0+f_2$. For $i\ge2$, the Zeckendorf representation of $2f_i$ consists of two distinct, nonconsecutive Fibonacci numbers. By uniqueness, the only possible coincidences with the third type are therefore
$$2f_2\ =\ f_1+f_3
    \qquad\text{and}\qquad
    2f_i\ =\ f_{i-2}+f_{i+1},\qquad i\ge3.$$
Since we have exhausted all four types, there are no other equalities between distinct unordered pairs. Furthermore,
each of the listed equalities accounts for exactly two representations of a sum.

The sum $0+0$ has only one representation.
\end{proof}

\begin{lemma}\label{lem:diff-coincidences}
Every positive integer has at most three representations as a difference of two Fibonacci numbers. Moreover, a positive integer has multiple such representations if and only if it is a Fibonacci number, in which case it has exactly three representations. The only coincidences among positive differences of Fibonacci 
numbers are
\begin{align*}
    f_i-0 &\ =\  f_{i+1}-f_{i-1}
           \ =\ f_{i+2}-f_{i+1}, \qquad i\ge2,\\
    f_1-0 &\ =\ f_2-f_1\ =\ f_3-f_2.
\end{align*}
\end{lemma}

\begin{proof}
Every positive difference of two Fibonacci numbers belongs to one of the following three types:
\begin{itemize}
    \item $f_j-0, \qquad j\ge 1$;
    \item $f_j-f_{j-1}, \qquad j\ge2$;
    \item $f_j-f_i, \qquad j\ge i+2$.
\end{itemize}
Clearly, a difference of the first type is a Fibonacci number. Moreover, by the Fibonacci recurrence,
$$f_j-f_{j-1}\ =\ f_{j-2}, \qquad j\ge3.$$
For $j=2$, we have $f_2-f_1=2-1=1=f_1$. Thus, differences of the second type are also Fibonacci numbers.

We now consider differences of the third type. Since $i\le j-2$, we have $f_i\le f_{j-2}$. Consequently,
$$f_{j-1}\ =\ f_j-f_{j-2}\ \le\ f_j-f_i\ <\ f_j,$$
or equivalently,
$$f_j-f_i\ \in\ [f_{j-1},f_j).$$
As the intervals
$$[f_2,f_3),\ [f_3,f_4),\ [f_4,f_5),\ldots$$
are pairwise disjoint, given a positive integer $d$ of the third type, the interval containing $d$ uniquely determines the larger Fibonacci number $f_j$. Once $f_j$ is determined, the smaller Fibonacci number is also uniquely determined by $f_i=f_j-d$. Hence, every positive integer has at most one representation of the third type. 

Since differences of the first two types are always Fibonacci numbers, a positive integer that is not a Fibonacci number has at most one representation as a difference of two Fibonacci numbers.

It remains to count the representations of a positive Fibonacci number $f_i$. For $i\ge2$, there is exactly one
representation of each of the three types:
$$f_i\ =\ f_i - 0, \qquad f_i\ =\ f_{i+2}-f_{i+1}, \qquad f_i\ = \ f_{i+1} - f_{i-1}.$$
The number $f_1=1$ is exceptional: it has one representation of the first type, two of the second type, and none of the third type. Precisely,
$$f_1\ =\ f_1-0 \ =\ f_2-f_1\ =\ f_3-f_2.$$
In either case, a positive Fibonacci number has exactly three representations as a difference of two Fibonacci
numbers. This completes the proof.
\end{proof}

\begin{proof}[Proof of Lemma~\ref{lem:deficit}]
Let $B\subseteq\F$ with $|B|=k\ge6$. Define
\begin{itemize}
    \item $a$: the number of equal-sum relations involving four distinct elements of $B$;
    \item $b$: the number of equal-sum relations involving three distinct elements of $B$;
    \item $t$: the number of positive differences having exactly three representations as differences of elements of $B$.
\end{itemize}

By Lemma~\ref{lem:coincidences}, each repeated sum has exactly two representations. Therefore,
$$|B+B|\ =\ \left(\binom{k}{2} + k\right) - a - b\ =\ \binom{k+1}{2}-a-b.$$

To count differences, observe that an equality $p+s=q+r$, where $p<q<r<s$, gives two pairs of equal positive differences:
$$q-p\ =\ s-r,\qquad r-p\ =\ s-q.$$
Similarly, an equality $p+r=2q$, where $p<q<r$, gives one pair of equal positive differences:
$$q-p\ =\ r-q.$$
Conversely, every pair of equal positive differences arises in one of these ways. Hence, there are $2a+b$ pairwise coincidences among positive differences. However, a positive difference with three representations is counted three times among the pairwise coincidences, although only two representations need to be discarded to count the difference once. Thus, each of the $t$ positive differences with three representations causes an overcount of one, which explains why the actual number of redundant representations is $2a+b-t$. By Lemma~\ref{lem:diff-coincidences},
$$|B-B|\ =\ 2\left[\binom{k}{2}-(2a+b-t)\right]+1.$$

Subtracting the two cardinalities gives
\begin{align}\label{eq:defexact}
    \Delta(B)
    &\ =\  |B-B|-|B+B|\nonumber\\
    & \ = \ 2\left[\binom{k}{2}-(2a+b-t)\right]+1
    -\left[\binom{k+1}{2}-a-b\right]\nonumber\\
    &\ =\  2\binom{k}{2}-\binom{k+1}{2}+1-3a-b+2t\nonumber\\
    &\ =\  \frac{2k(k-1)-k(k+1)+2}{2}-3a-b+2t\nonumber\\
    &\ =\ \frac{(k-1)(k-2)}{2}-3a-b+2t\nonumber\\
    &\ =\  \binom{k-1}{2}-3a-b+2t.
\end{align}

It remains to estimate $3a+b-2t$.

\medskip
\noindent\textbf{Case 1: $0\notin B$.}
In this case, $a=t=0$. Every three-element equal-sum relation has the form $2q=p+r$ with $p<q<r$. By Lemma~\ref{lem:coincidences}, each $q$ determines at most one such relation. Since neither the smallest nor the largest element of $B$ can serve as $q$, we have $b\le k-2$. Hence,
$$\Delta(B)\ \ge\ \binom{k-1}{2}-(k-2)\ =\ \frac{(k-2)(k-3)}2.$$
The bound is sharp. Indeed, take $B=\{f_1,\ldots,f_k\}$. In this case, every element $f_i$ with $2\le i\le k-1$
is the middle term of exactly one three-element equal-sum relation. Thus, $b=k-2$. Since $a=t=0$, we obtain
$$\Delta(B)\ =\ \binom{k-1}{2}-(k-2)\ =\ \frac{(k-2)(k-3)}{2}.$$
\medskip
\noindent\textbf{Case 2: $0\in B$.}
Partition the indices of the positive Fibonacci numbers in $B$ into maximal runs of consecutive indices, of
lengths $r_1,\ldots,r_h$. For example, the indices $1,2,3,5,6,8$ form three runs of lengths $3,2,1$. Since $0\in B$ and the runs account for all positive Fibonacci numbers in $B$, we have $\sum_jr_j=k-1$.

By Lemmas~\ref{lem:coincidences} and \ref{lem:diff-coincidences}, counting consecutive triples and quadruples gives
$$a\ =\ \sum_j(r_j-2)_+,\qquad t\ =\ \sum_j(r_j-3)_++\varepsilon,$$
where $(v)_+=\max\{v,0\}$ and $\varepsilon=1$ if $1,2,3\in B$, and $\varepsilon=0$ otherwise. Thus,
\begin{align*}
    3a-2t
    &\ =\ 3\sum_{j=1}^h(r_j-2)_+
    -2\left(\sum_{j=1}^h(r_j-3)_++\varepsilon\right)\\
    &\ =\ \sum_{j=1}^h\left[3(r_j-2)_+
    -2(r_j-3)_+\right]-2\varepsilon.
\end{align*}
Observe that
$$3(r_j-2)_+-2(r_j-3)_+\ =\ 
    \begin{cases}
        0, & r_j=1,2,\\
        r_j, & r_j\ge3.
    \end{cases}$$
Consequently, only runs of length at least three contribute to the sum, giving
$$3a-2t\ =\ \sum_{r_j\ge3}r_j-2\varepsilon.$$
Furthermore, every three-element equal-sum relation has the form $2f_i=p+f_{i+1}$ for some $p\in B$. We associate each such relation with the consecutive pair $(f_i,f_{i+1})$, where $f_i$ is the number being doubled. By Lemma~\ref{lem:coincidences}, distinct three-element relations are associated with distinct consecutive pairs. Since a run of length $r_j$ contains exactly $r_j-1$ consecutive pairs, we obtain
$$b\ \le\ \sum_j(r_j-1)\ =\ k-1-h,$$
where $h$ is the number of maximal runs. 

We now distinguish three possibilities.
\begin{itemize}
    \item If $\varepsilon=1$, then 
    $$3a-2t\ \le\ k-3, \qquad b\ \le\ k-2.$$

    \item If $\varepsilon=0$ and some run has length less than three, then 
    $$3a-2t\ \le\ k-2.$$ 
    Since $k\ge6$, there must be at least two runs, giving 
    $$b\ \le\ k-3.$$

    \item If $\varepsilon=0$ and every run has length at least three, then the first run cannot begin with $f_1$. Thus, the first run begins with $f_i$ for some $i\ge2$, and its first three elements are $f_i,f_{i+1},f_{i+2}$. Since this is the first run, no positive Fibonacci number smaller than  $f_i$ belongs to $B$. By Lemma~\ref{lem:coincidences}, neither of its first two elements can be the middle term of a three-element equal-sum relation. We can therefore  improve our previous upper bound on $b$ by two:
    $$b\ \le\ \sum_{j=1}^h(r_j-1)-2
    \ =\ k-3-h\ \le\ k-4.$$
    Thus, 
    $$b\ \le\ k-4, \qquad 3a-2t\ \le\ k-1.$$
\end{itemize}

In all three cases, $3a+b-2t\le2k-5$. Substituting into \eqref{eq:defexact}, we obtain
$$\Delta(B)\ \ge\ \binom{k-1}{2}-(2k-5)\ =\ \frac{(k-3)(k-4)}2.$$

Finally, the equality is attained by $B=\{0,f_1,\ldots,f_{k-1}\}$, for which $a=t=k-3$ and $b=k-2$.
\end{proof}

We now use Lemma \ref{lem:deficit} to restrict the possible cardinalities of $B$ when adjoining one or two wildcards produces an MSTD set.

\subsubsection{Adding one wildcard}
Let $B\subseteq\F$ with $|B|=k$, and let $x\notin\F$. When we add $x$ to $B$, the only potentially new sums are
$$x+b,\quad b\in B,\qquad \text{and}\qquad 2x.$$
There are at most $k+1$ such sums. By \eqref{eq:add} and Lemma~\ref{lem:deficit}, for $k\ge 8$, we have
\begin{align*}
    \Delta(B\cup\{x\})
    &\ \ge\ \Delta(B)-(k+1)\\
    &\ \ge\ \frac{(k-3)(k-4)}{2}-(k+1)\\
    &\ =\ \frac{k^2-9k+10}{2}\ \ge\ 1.
\end{align*}
Hence, adding one wildcard to a set of eight or more Fibonacci numbers cannot produce an MSTD set.

What happens when $k<8$? If $k\le 6$, then $B\cup\{x\}$ has at most seven elements. By Hegarty's theorem \cite{Hegarty}, every MSTD set has at least eight elements, so these cases are immediately ruled out.

It remains to consider the case $k=7$. If $B\cup\{x\}$ were an MSTD set, it would have exactly eight elements. By Hegarty's classification of eight-element MSTD sets \cite{Hegarty}, $B\cup\{x\}$ must be an affine image of
$$H\ =\ \{0,2,3,4,7,11,12,14\}.$$
Rather than trying to identify all affine images of $H$, we look for a property of $H$ that is incompatible with the additive properties of Fibonacci numbers.

Observe that
$$14\ =\ 0+14\ =\ 2+12\ =\ 3+11\ =\ 7+7.$$
In other words, the number $14$ has four distinct unordered representations as a sum of two elements of $H$. Furthermore, no element of $H$ participates in more than one of these four representations. Consequently, deleting any single element of $H$ destroys at most one representation, leaving at least three. This property is preserved under affine transformations. Now delete the wildcard $x$ from $B\cup\{x\}$. The remaining seven elements are all Fibonacci numbers, so some integer has at least three unordered representations as a sum of two Fibonacci numbers. However, as shown in Lemma \ref{lem:coincidences}, every integer has at most two such representations. This is a contradiction.

Having exhausted all possible values of $k$, we conclude that one wildcard never suffices to produce an MSTD set.

\subsubsection{Adding two wildcards}
Let us now consider two distinct non-Fibonacci integers $x$ and $y$. When we add these two wildcards to $B$, the potentially new sums are
\[
    \underbrace{x+b}_{b\in B},\qquad
    \underbrace{y+b}_{b\in B},\qquad
    2x,\quad x+y,\quad 2y.
\]
Thus, there are at most $2k+3$ new sums. As before, the number of differences cannot decrease. By \eqref{eq:add} and
Lemma~\ref{lem:deficit}, we have, for $k\ge 6$,
$$\Delta(B\cup\{x,y\})\ \ge\ \frac{(k-3)(k-4)}{2}-2k-3.$$
The right-hand side is positive whenever $k\ge 11$. Therefore, adding two wildcards cannot produce an MSTD set if our original set contains at least eleven Fibonacci numbers.

On the other hand, if $k\le 5$, then $B\cup\{x,y\}$ has at most seven elements, so Hegarty's theorem \cite{Hegarty} again rules out these cases. We are consequently left with only five possible values of $k$:
$$6\ \le\ k\ \le\ 10.$$
At this point, it is tempting to use a computer to examine all the remaining possibilities. However, there is an important obstacle: although we have bounded the cardinality of $B$, there are still infinitely many ways to select its elements from $\F$, and infinitely many choices for the wildcards $x$ and $y$. How can we turn this infinite problem into a finite computational search? This brings us to the second restriction. 

\subsection{The second restriction: Possible values of wildcards}\label{wildcard-type}
Suppose $B\subset\mathcal{F}$ and $A=B\cup\{x,y\}$ is MSTD with $6\le k=|B|\le10$ and $x,y$ distinct and not in $B$. Let
$$D\ :=\ (B-B)\cap\mathbb{Z}_{>0}$$
be the set of positive differences between elements of $B$. Define
$$d(x)\ :=\ |\{|x-b|:b\in B\}\backslash D|,$$
which counts the number of new distinct positive differences
introduced by adding $x$ to $B$. There are at most $2k+3$ additional sums and at least $2d(x)$ additional signed differences. Since $A$ is MSTD, we have
\begin{align*}
    1&\ \le\ |A+A|-|A-A|\\
    &\ \le\ |B+B|+2k+3-|B-B|-2d(x)\\
    &\ =\ 2k+3-\Delta(B)-2d(x).
\end{align*}
Rearranging gives
$$2d(x)\ \le\ 2k+2-\Delta(B).$$
Dividing by two and using the fact that $d(x)$ is an integer, we conclude that
$$d(x)\ \le\ k+1-\left\lceil \frac{\Delta(B)}{2}\right\rceil.$$
The same argument applies to $y$. Therefore,
\begin{equation}\label{eq:cap}
    d(x),d(y)\ \le\ k+1 -\left\lceil \frac{\Delta(B)}{2}\right\rceil.
\end{equation}
For $k=6,7,8,9,10$, respectively, Lemma~\ref{lem:deficit} bounds the right side by $5,5,4,2,0$. As each is less than $k$, either a new absolute difference coincides with an old one or two new absolute differences coincide. In the first case, $x=b\pm d$ with $b\in B,d\in D$, and in the second, $x=(b+b')/2$ for distinct $b,b'\in B$. The same holds for $y$. Thus, it suffices to use the finite candidate set
\begin{equation}\label{eq:cand}
 C(B)\ :=\ \{b\pm d\,:\,b\in B,d\in D\}\cup\{(b+b')/2\,:\,b,b'\in B,\ b\ne b'\}.
\end{equation}
Note that $C(B)$ may contain noninteger values of the form $(b+b')/2$. We retain these candidates because enlarging the candidate set does not compromise our nonexistence argument: if no pair of candidates in $C(B)$ produces an MSTD set, then certainly no pair of integer candidates does. 

We can further reduce the candidate set when $k\ge8$. Suppose that a candidate $x\notin B$ arises only as a midpoint; that is, $x=(b+b')/2$ for some distinct $b,b'\in B$, but $x$ cannot be expressed as $b\pm d$ for any $b\in B$ and $d\in D$. The latter condition implies that $|x-b|\notin D$ for every $b\in B$. Thus, all $k$ distances $|x-b|$, with $b\in B$, are new, although some of them  coincide. By Lemma~\ref{lem:coincidences}, the sum $2x$ has at most two unordered representations as a sum of two Fibonacci numbers. Therefore, among the $k$ distances, there are at most two pairs of coincident distances. It follows that
$$d(x)\ \ge\ k-2.$$
For $k=8,9,10$, this lower bound is $6,7,8$, respectively, whereas the corresponding upper bounds from \eqref{eq:cap}
are $4,2,0$. This is a contradiction. Hence, when $k\ge8$, we may exclude all candidates arising only as midpoints
and restrict our search to
$$\{b\pm d\,:\,b\in B,\ d\in D\}.$$

We can also rule out two entire cases without any computation: those in which $0\notin B$ and $k\in\{9,10\}$. Recall from Lemma~\ref{lem:deficit} that when $0\notin B$,
$$\Delta(B)\ \ge\ \frac{(k-2)(k-3)}{2}.$$
On the other hand, since $d(x)\ge0$, Inequality \eqref{eq:cap} implies that
$$\Delta(B)\ \le\ 2k+2.$$
When $k=9$, these two inequalities give $21\le\Delta(B)\le20$, and when $k=10$, they give $28\le\Delta(B)\le22$. Both are contradictions. Consequently, no computational search is necessary when $k\in\{9,10\}$ and $0\notin B$.

In summary, the preceding reductions allow us to restrict our search for the two wildcards $x$ and $y$ as follows:
\begin{itemize}
    \item For $k\in\{6,7\}$,  we search among candidates of the forms
    $$b\pm d \quad\text{and}\quad \frac{b+b'}{2},$$
    where $b,b'\in B$, $b\ne b'$, and $d\in D$.

    \item For $k=8$,  we search only among candidates of the form $b\pm d$.

    \item For $k\in\{9,10\}$, we need only consider sets $B$ containing zero and search among candidates
    of the form $b\pm d$.
\end{itemize}
In each case, we require $x$ and $y$ to be distinct, not in $B$, and to satisfy \eqref{eq:cap}.

\subsection{An invariant: Compression of indices}
The second reduction concerns the selection of the Fibonacci numbers themselves. The cardinalities of the sumset and difference set depend on which additive relations hold among the elements, rather than on the magnitudes of the elements. The following lemma, which is proved in Appendix \ref{app:certificate}, shows that sufficiently large gaps between Fibonacci indices can be shortened without changing the relevant additive relations. This allows us to replace infinitely many choices of Fibonacci numbers with finitely many representative configurations.

\begin{lemma}\label{lem:compress}
Take $(L,T,G)=(10,5,7)$ or $(16,6,9)$. Given standard Fibonacci indices $2\le i_1<\cdots<i_s$, define $j_1=\min(i_1,T)$ and $j_{\ell+1}=j_\ell+\min(i_{\ell+1}-i_\ell,G)$ with $1\le \ell\le s-1$. For all integers $c_\ell$ with $\sum_{\ell=1}^s|c_\ell|\le L$,
$$\sum_{\ell=1}^s c_\ell F_{i_\ell}\ =\ 0\quad\Longleftrightarrow\quad\sum_{\ell=1}^{s} c_\ell F_{j_\ell}\ =\ 0.$$
\end{lemma}

We explain how Lemma~\ref{lem:compress} allows us to reduce the search over infinitely many Fibonacci base sets
to a search over finitely many index configurations. Recall that the MSTD property of a set $A$ depends on the
cardinalities of its sumset and difference set. To determine $|A+A|$, we need to know which pairs of elements produce the same sum. In other words, we need to know when an equality of the form $a+b=c+d$ holds, where $\{a,b\}$ and $\{c,d\}$ are distinct unordered pairs of elements of $A$ (allowing repeated elements within each pair). Similarly, to determine $|A-A|$, we need to know when an equality of the form $a-b=c-d$ holds. However, notice that
$$a-b\ =\ c-d \quad\Longleftrightarrow\quad a+d\ =\ c+b.$$
Consequently, if the index compression preserves the distinctness of the elements of $A$ and preserves every equality of the form $a+b=c+d$ in both directions, then neither $|A+A|$ nor $|A-A|$ changes. In particular, the
MSTD property is preserved.

Recall from \eqref{eq:cand} that each wildcard can be expressed in at least one of the following two forms:
\begin{itemize}
    \item Type I: $u=b\pm d$, where $b\in B$ and $d\in D$.
    \item Type II: $u=(b+b')/2$, where $b,b'\in B$
    are distinct.
\end{itemize}

Since every $d\in D$ is the positive difference of two elements of $B$, a wildcard of Type I can be written as
$$u\ =\ b_1\pm(b_2-b_3),$$
where $b_1,b_2,b_3\in B$. Thus, it is an integer linear combination of at most three Fibonacci terms, with the
sum of the absolute values of its coefficients at most three. A wildcard of Type II can be written as
$$u\ =\ \frac{b_1+b_2}{2},$$
where $b_1,b_2\in B$. Multiplying this expression by two gives an integer linear combination of two Fibonacci terms.

Consider an equality $a+b=c+d$, where $\{a,b\}$ and $\{c,d\}$ are distinct unordered pairs of elements of $A$ (allowing repeated elements within each pair). Substituting the expressions for the wildcards and moving all terms to one side gives a linear relation among Fibonacci numbers. To apply Lemma~\ref{lem:compress}, we need an upper bound on the sum of the absolute values of the coefficients in this relation.

\medskip
\noindent\textbf{Case 1:} Both wildcards are of Type I. Since $x\neq y$, at least one of the four terms in $a+b=c+d$ belongs to $B$. Then at most three of the four terms are wildcard occurrences.

Each wildcard occurrence contributes at most three to the sum of the absolute values of the coefficients,
whereas each occurrence of an element in $B$ contributes at most one. Thus, the largest possible contribution
occurs when there are three wildcard occurrences and one element of $B$. In this case, the
sum of the absolute values of the coefficients is at most $3+3+3+1=10$. 

Therefore, when both wildcards are of Type I, it suffices to preserve Fibonacci relations whose coefficients satisfy
$\sum_{\ell=1}^s|c_\ell|\le10$. This explains our choice of $L=10$ in this case.

\medskip
\noindent\textbf{Case 2:} At least one wildcard is of Type II. In this case, some expressions may have denominator
two. To obtain integer coefficients, we multiply the equality
$$a+b-c-d\ =\ 0$$
by two whenever a Type II wildcard occurs in it. After multiplication by two, the contribution of each element of $B$ to the sum of the absolute values of the coefficients is at most $2$, of a Type I wildcard is at most $6$, and of a Type II wildcard is at most $2$.

As in Case 1, we only need to consider equalities involving at least one element of $B$. Since the equality contains at least one Type II wildcard and at least one element of $B$, the sum of the absolute values of the coefficients
is at most $6+6+2+2=16$. Thus, when midpoint candidates are allowed, it suffices to preserve Fibonacci relations whose coefficients satisfy $\sum_{\ell=1}^s|c_\ell|\le16$. This explains our choice of $L=16$ in this case.

The above analysis and Lemma \ref{lem:compress} show that our compression preserves distinctness and the MSTD property. Indeed, write the positive elements of $B$ as
$$F_{i_1},F_{i_2},\ldots,F_{i_s}, \qquad 2\le i_1<i_2<\cdots<i_s.$$
In particular, let $B'$ be the set obtained by replacing each $F_{i_\ell}$ with $F_{j_\ell}$ in Lemma \ref{lem:compress}, keeping zero unchanged if $0\in B$. We also replace every Fibonacci term in the chosen expressions for $x$ and $y$ by its corresponding compressed Fibonacci term. Denote the resulting wildcards by $x'$ and $y'$, and let $$A'\ :=\ B'\cup\{x',y'\}.$$

No two originally distinct elements become equal after compression because an equality between two elements also gives a Fibonacci relation after substituting the wildcard expressions, and the coefficient bounds for such relations are no larger than those in Lemma \ref{lem:compress}. Moreover, the compressed positive indices remain strictly increasing, so the elements of $B'$ are distinct. Furthermore, by  Lemma~\ref{lem:compress}, every equality between two sums of elements of $A$ holds if and only if the corresponding equality holds in $A'$. Therefore, $A$ is MSTD if and only if $A'$ is MSTD.

There is one final technical point. After compression, $x'$ and $y'$ may be half-integers or Fibonacci numbers that do not belong to $B'$, even if the original wildcards were non-Fibonacci integers. This does not cause a problem because we are proving a nonexistence result. Allowing these additional possibilities only enlarges the collection of sets examined in the computational search.

The restrictions and invariant established above transform the original infinite problem into a finite search, which we now describe in detail. 

\subsection{A finite search} For each $k\in\{6,7,8,9,10\}$, we distinguish between the cases $0\in B$ and $0\notin B$. Let $z=1$ if $0\in B$ and $z=0$ otherwise. Thus, the number of positive Fibonacci elements in $B$ is $s=k-z$.

By Subsection \ref{wildcard-type} and Lemma~\ref{lem:compress}, it suffices to consider index configurations
$$2\ \le\ j_1\ <\ j_2\ <\ \cdots\ <\ j_s$$
satisfying the following restrictions:
\begin{itemize}
    \item For $k\in\{6,7\}$, we require
    $$2\ \le\ j_1\ \le\ 6 \quad\text{and}\quad 1\ \le\ j_{\ell+1}-j_\ell\ \le\ 9.$$
    \item For $k\in\{8,9,10\}$, we require
    $$2\ \le\ j_1\ \le\ 5 \quad\text{and}\quad 1\ \le\ j_{\ell+1}-j_\ell\ \le\ 7.$$
\end{itemize}
In both cases, the restrictions on successive gaps apply for every $\ell\in\{1,\ldots,s-1\}$. Recall also from Subsection \ref{wildcard-type} that the cases $k\in\{9,10\}$ with $z=0$ have already been ruled out analytically and therefore require no computational search.

For each index configuration, we construct the corresponding set $B$ and perform the following three steps.

\begin{enumerate}[label=\arabic*.]

    \item Checking the deficit. Compute $\Delta(B)$ using the exact formula \eqref{eq:defexact}. If $\Delta(B)\ge 2k+3$, discard the set $B$, since adding two wildcards cannot produce an MSTD set in this case.

    Otherwise, compute the sumset and the set of positive differences directly:
    $$S\ :=\ B+B\quad\text{and}\quad D\ :=\ (B-B)\cap\pos.$$
    As an additional consistency check, verify that
    $$\Delta(B)\ =\ 2|D|+1-|S|.$$

    \item Generating and filtering wildcard candidates. Construct the candidate set described in \eqref{eq:cand}, omitting midpoint-only candidates when $k\ge8$. Remove all candidates belonging to $B$.

    For each remaining candidate $x$, let
    $$D_x\ :=\ \{|x-b|\,:\,b\in B\}\backslash D$$
    and
    $$S_x\ :=\ \left(\{x+b\,:\,b\in B\}\cup\{2x\}\right)\backslash S.$$
    Thus, $D_x$ and $S_x$ are the sets of new positive differences and new sums, respectively, introduced by adding $x$ to $B$.

    Due to \eqref{eq:cap}, discard $x$ if
    $$|D_x|\ >\ 
        \left\lfloor\frac{2k+2-\Delta(B)}{2}\right\rfloor.$$

    We can also discard $x$ if
    $$|S_x|+k+2-2|D_x|\ \le\ \Delta(B)$$
    because after adding $x$ to $B$, a second wildcard can introduce at most $k+2$ additional sums. 

    \item Testing pairs of wildcard candidates. For every unordered pair of distinct candidates $x,y$ surviving Step 2, let
    \begin{align*}
        D_{x,y}&\ :=\ \left(D_x\cup D_y\cup\{|x-y|\}\right)\backslash D,\\
        S_{x,y}&\ :=\ \left(S_x\cup S_y\cup \{x+y\}\right)\backslash S.
    \end{align*}
    These are precisely the sets of new positive differences and new sums, respectively, introduced by adding both $x$ and $y$ to $B$. Then $A$ is MSTD if and only if
    $$|S_{x,y}|-2|D_{x,y}|\ >\ \Delta(B).$$
    We test this inequality for every remaining pair.
\end{enumerate}

A straightforward Python program implements the above algorithm and finds no MSTD sets.

\begin{question}
Can one prove $w(\F)=3$ without an exhaustive computer search? Can one classify all MSTD sets attaining this minimum?
\end{question}

\section{Relative discrepancy: how large a proportion?}\label{sec:relative}
\subsection{Relative discrepancy for the Fibonacci case}
Having established that at least three non-Fibonacci elements are necessary and that three can suffice to obtain an MSTD set, we now turn our attention to larger MSTD sets. Are three non-Fibonacci numbers still sufficient to construct MSTD
sets of arbitrarily large size, or must the number of non-Fibonacci elements grow with the size of the set? If the latter is true, must this growth be proportional to the size of the set, or can we construct arbitrarily
large MSTD sets in which the proportion of non-Fibonacci elements is arbitrarily small? These questions naturally
lead us from the notion of absolute discrepancy to that of relative discrepancy.
\begin{question}\label{q:rel}
Does there exist a sequence of MSTD sets $(A_n)$ with $|A_n|\to\infty$ such that $|A_n\cap\F|/|A_n|\to1$?
\end{question}
The answer is negative. We first prove a simple quantitative bound and then improve it. The point of presenting both arguments is to illustrate how inspecting a proof for unused information can lead to a stronger result.
\begin{proposition}\label{easy_bound}
For every sequence of MSTD sets $(A_n)_{n=1}^\infty$ with $|A_n|\to\infty$,
$$\liminf_{n\to\infty}\frac{|A_n\backslash \F|}{|A_n|}\ \ge\ 1-\frac{1}{\sqrt{2}}\ =\ 0.2928932\ldots.$$
\end{proposition}

\begin{proof}
For any two indices $i$ and $j$ with $i\le j-2$, we have
$$f_{j-1}\ =\ f_j-f_{j-2}\ \le\ f_j-f_i\ <\ f_j.$$
In other words, whenever $f_i$ and $f_j$ have nonconsecutive indices, the difference $f_j-f_i$ belongs to the interval $[f_{j-1},f_j)$. Notice that these intervals are pairwise disjoint for different values of $j$. Therefore,
all differences arising from pairs of positive Fibonacci numbers with nonconsecutive indices are distinct.

Now let $A$ be an MSTD set and write
$$k\ =\ |A|\quad\text{and}\quad m\ =\ |A\cap(\F\setminus\{0\})|.$$
Suppose first that $m\ge1$. Among the $m$ distinct positive Fibonacci numbers in $A$, there are $\binom{m}{2}$ unordered pairs of distinct elements. Of these pairs, at most $m-1$ consist of Fibonacci numbers with consecutive indices. By our preceding observation, the remaining pairs produce distinct positive differences. Hence, $A-A$
contains at least
$$\binom{m}{2}-(m-1)$$
distinct positive integers. Since every positive difference is accompanied by its negative, and since $0\in A-A$, we obtain
$$|A-A|\ \ge\ 2\left(\binom{m}{2}-(m-1)\right)+1\ =\ m^2-3m+3.$$

On the other hand, by \eqref{eq:trivial}, we have
$$|A+A|\ \le\ \frac{k(k+1)}{2}.$$
Since $A$ is MSTD, it follows that
$$m^2-3m+3\ \le\ |A-A|\ <\ |A+A|\ \le\ \frac{k(k+1)}{2}.$$
Dividing by $k^2$ and rearranging, we obtain
$$\left(\frac{m}{k}\right)^2\ <\ \frac12+\frac{1}{2k}
      +\frac{3}{k}\cdot\frac{m}{k}
      -\frac{3}{k^2}.$$
Using the fact that $m/k\le1$, we further obtain
$$\frac{m}{k}\ <\ \sqrt{\frac12+\frac{7}{2k}}.$$
Note that this last inequality also holds trivially when $m=0$.

Since $m$ counts only the positive Fibonacci numbers in $A$, the total number of Fibonacci numbers in $A$
is at most $m+1$. Therefore,
$$\frac{|A\cap\F|}{|A|}\ \le\ \frac{m+1}{k}\ <\ \sqrt{\frac12+\frac{7}{2k}}+\frac1k.$$
It follows that the proportion of non-Fibonacci numbers in $A$ satisfies
$$\frac{|A\setminus\F|}{|A|}\ =\ 1-\frac{|A\cap\F|}{|A|}\ >\ 1-\sqrt{\frac12+\frac{7}{2k}}-\frac1k.$$

Now let $(A_n)_{n=1}^\infty$ be a sequence of MSTD sets with $|A_n|\to\infty$. Applying the above inequality
to each $A_n$, we obtain
$$\frac{|A_n\setminus\F|}{|A_n|}\ >\ 1-\sqrt{\frac12+\frac{7}{2|A_n|}}-\frac{1}{|A_n|}.$$
Since $|A_n|\to\infty$, the right-hand side converges to $1-1/\sqrt{2}$. Taking the limit inferior of both sides yields
$$\liminf_{n\to\infty}\frac{|A_n\setminus\F|}{|A_n|}\ \ge\ 1-\frac{1}{\sqrt{2}},$$
as desired.
\end{proof}

The preceding proof is elegant in its simplicity, but it ignores all differences involving wildcards, even though we have just shown that wildcards must constitute a substantial proportion of an MSTD set. This illustrates a common trade-off in mathematics between the simplicity of an argument and the strength of its conclusion. While a simple argument may suffice to establish a reasonable bound, obtaining a stronger bound often requires a more careful examination of information that the original argument overlooks. Can we exploit the additional differences contributed by the wildcards to improve our bound? As we show next, the answer is yes.

\begin{proof}[Proof of Theorem \ref{thm:elementary}]
Let $A$ be an MSTD set and write
$$B\ :=\ A\cap(\F\setminus\{0\})\quad\text{and}\quad W\ =\ A\setminus B.$$
Let $k=|A|$, $m=|B|$, and $r=|W|$, so that $k=m+r$.

For each $x\in W$, define
$$T_x\ =\ (x-B)\setminus(B-B).$$
In other words, $T_x$ consists of the differences of the form $x-b$, where $b\in B$, that are not already
present in $B-B$. Thus, each element of $T_x$ represents a new difference that was not counted in the proof of Proposition \ref{easy_bound}.

Ideally, each of the $r$ elements of $W$ would contribute $m$ new differences of the form $x-b$, where $b\in B$, giving us $rm$ additional differences. However, there are two obstacles to achieving this count. First, some differences of the form $x-b$ may already belong to $B-B$. Second, even if two differences are new, they may coincide with each other. For instance, two distinct $x$ and $y$ in $W$ may satisfy
$x-b=y-b'$ for some $b,b'\in B$. To overcome these obstacles, we establish the following two estimates:
\begin{align}
    \sum_{x\in W}|T_x|&\ \ge\  rm-O(k), \label{eq:mixed-first}\\
    \sum_{x,y\in W}|T_x\cap T_y|&\ \le\  rm+r(r-1)+O(r^{3/2}).
    \label{eq:mixed-second}
\end{align}
Here, the notation $O(g)$ denotes a quantity whose absolute value is bounded above by $Cg$ for some constant $C>0$ independent of the finite sets under consideration.

The first estimate tells us that relatively few of the $rm$ potential differences are already present in $B-B$.
The second estimate controls the extent to which the sets $T_x$ overlap. We establish these two estimates
in Appendix \ref{twobounds}. For now, let us see how they can be used to obtain the desired conclusion.

Let
$$U\ :=\ \bigcup_{x\in W}T_x.$$
Our goal is to obtain a lower bound on $|U|$, the number of distinct new differences contributed by the wildcards.
Notice that $U\subseteq A-A$ and, by construction, $U\cap(B-B)=\emptyset$. Therefore,
$$|A-A|\ \ge\  |B-B|+|U|.$$

For each $d\in U$, let $v(d)$ denote the number of sets $T_x$ containing $d$. More precisely, define
$$v(d)\ :=\ |\{x\in W:d\in T_x\}|.$$
We can count the total number of elements in the sets $T_x$, including repetitions across different sets, in two different ways. On the one hand, we can count the elements of each set $T_x$ and then add these counts
together. On the other hand, we can count how many times each $d\in U$ appears among these sets. Hence,
$$\sum_{d\in U}v(d)\ =\ \sum_{x\in W}|T_x|.$$
Similarly, if a difference $d$ belongs to exactly $v(d)$ of the sets $T_x$, then there are exactly $v(d)^2$
ordered pairs $(x,y)$ for which $d\in T_x\cap T_y$. Summing over all $d\in U$, we obtain
$$\sum_{d\in U}v(d)^2\ =\ \sum_{x,y\in W}|T_x\cap T_y|.$$

We now apply the Cauchy--Schwarz inequality:
$$\left(\sum_{d\in U}v(d)\right)^2\ \le\ \left(\sum_{d\in U}1^2\right)\left(\sum_{d\in U}v(d)^2\right)\ =\ |U|\sum_{d\in U}v(d)^2.$$
Using the two counting identities established above and rearranging, we obtain
\begin{equation}\label{eq:cs}
    |U|\ \ge\ \frac{\left(\displaystyle\sum_{x\in W}|T_x|\right)^2}{\displaystyle\sum_{x,y\in W}|T_x\cap T_y|},
\end{equation}
assuming $U\neq \emptyset$.

We now apply this argument to a sequence of MSTD sets $(A_n)_{n=1}^\infty$ with $|A_n|\to\infty$. For each
$n$, let
$$k_n\ =\ |A_n|,\qquad m_n\ =\ |A_n\cap(\F\setminus\{0\})|, \qquad r_n\ =\ k_n-m_n.$$
Let
$$\alpha\ :=\ \limsup_{n\to\infty}\frac{m_n}{k_n}.$$
Our goal is to show that $\alpha\le\alpha_0$.

By the definition of the limit superior, there exists a subsequence along which $\frac{m_n}{k_n}\to\alpha$. Since $r_n=k_n-m_n$, we also have
$$\frac{r_n}{k_n}\ =\ 1-\frac{m_n}{k_n}\ \to\ 1-\alpha.$$

If $\alpha=0$, then certainly $\alpha\le\alpha_0$. Moreover, by Proposition \ref{easy_bound}, we already
know that $\alpha\le1/\sqrt{2}<1$. Thus, we may assume that $0<\alpha<1$. Let $U_n$ denote the set $U$ corresponding to $A_n$. By \eqref{eq:mixed-first} and \eqref{eq:mixed-second}, there exist constants $C_1,C_2>0$ such that
$$\sum_{x\in W_n}|T_x|\ \ge\  r_nm_n-C_1k_n$$
and
$$\sum_{x,y\in W_n}|T_x\cap T_y|\ \le\ r_nm_n+r_n(r_n-1)+C_2r_n^{3/2}.$$
Notice that
$$\frac{r_nm_n-C_1k_n}{k_n^2}\ =\ \frac{r_n}{k_n}\cdot\frac{m_n}{k_n}-\frac{C_1}{k_n}\ \to\ (1-\alpha)\alpha\ >\ 0.$$
Therefore, $r_nm_n-C_1k_n$ is positive for all sufficiently large $n$. In particular, $U_n$ is nonempty, and we can apply \eqref{eq:cs} to obtain
$$|U_n|\ \ge\ \frac{(r_nm_n-C_1k_n)^2}{r_nm_n+r_n(r_n-1)+C_2r_n^{3/2}}.$$

Dividing both sides by $k_n^2$, we obtain
$$\frac{|U_n|}{k_n^2}\ \ge\ \frac{\left(\frac{r_n}{k_n}\frac{m_n}{k_n}-\frac{C_1}{k_n}\right)^2}{\frac{r_n}{k_n}\frac{m_n}{k_n}+\left(\frac{r_n}{k_n}\right)^2-\frac{r_n}{k_n^2}+\frac{C_2r_n^{3/2}}{k_n^2}}.$$
Since $r_n\le k_n$ and $k_n\to\infty$, we have
$$0\ \le\ \frac{r_n}{k_n^2}\ \le\ \frac1{k_n}\ \to\ 0\quad\text{and}\quad 0\ \le\ \frac{r_n^{3/2}}{k_n^2}
    \ \le\ \frac1{\sqrt{k_n}}\ \to\ 0.$$
Consequently, taking the limit inferior of both sides gives
\begin{equation}\label{e10}\liminf_{n\to\infty}\frac{|U_n|}{k_n^2}\ \ge\  \frac{((1-\alpha)\alpha)^2}{(1-\alpha)\alpha+(1-\alpha)^2}\ =\ \frac{(1-\alpha)^2\alpha^2}{1-\alpha}\ =\ (1-\alpha)\alpha^2.\end{equation}

Recall from the proof of Proposition \ref{easy_bound} that the differences between elements of $B_n$ alone give
us the lower bound
$$|B_n-B_n|\ \ge\  m_n^2-3m_n+3$$
whenever $m_n\ge1$. Since $\alpha>0$, this condition holds for all sufficiently large $n$. Combining these differences with the additional differences in $U_n$, we obtain
$$|A_n-A_n|\ \ge\ |B_n-B_n|+|U_n|\ \ge\ m_n^2-3m_n+3+|U_n|.$$
Due to \eqref{e10}, dividing by $k_n^2$ and taking the limit inferior yields
\begin{equation}\label{e11}\liminf_{n\to\infty}\frac{|A_n-A_n|}{k_n^2}\ \ge\ \alpha^2+(1-\alpha)\alpha^2\ =\ \alpha^2(2-\alpha).\end{equation}
On the other hand, since $A_n$ is MSTD,
$$|A_n-A_n|\ <\ |A_n+A_n|\ \le\ \frac{k_n(k_n+1)}2.$$
Hence,
\begin{equation}\label{e12}\frac{|A_n-A_n|}{k_n^2}\ <\ \frac12+\frac1{2k_n}.\end{equation}
Taking the limit inferior and combining \eqref{e11} and \eqref{e12}, we conclude that
$$\alpha^2(2-\alpha)\ \le\ \frac12.$$

Consider the function $g(t)=t^2(2-t)$ on $[0,1]$. Since $g(0)=0$ and $g(1)=1$, the Intermediate Value Theorem guarantees that there exists $\alpha_0\in(0,1)$ such that $g(\alpha_0)=1/2$. Moreover,
$$g'(t)\ =\ 4t-3t^2=t(4-3t)\ >\ 0$$
for every $t\in(0,1)$. Therefore, $g$ is strictly increasing on $[0,1]$, and $\alpha_0$ is unique. Since $g(\alpha)\le1/2=g(\alpha_0)$, we must have $\alpha\le\alpha_0$. Recalling the definition of $\alpha$, we obtain
$$\limsup_{n\to\infty}\frac{|A_n\cap(\F\setminus\{0\})|}{|A_n|}\ \le\ \alpha_0.$$
Since including zero changes the proportion by at most $1/|A_n|$, which tends to zero, we also have
$$\limsup_{n\to\infty}\frac{|A_n\cap\F|}{|A_n|}\ \le\ \alpha_0.$$
This proves the desired conclusion, subject to establishing the two estimates \eqref{eq:mixed-first} and
\eqref{eq:mixed-second}, which we address in Appendix \ref{twobounds}.
\end{proof}

Our theorem shows that, asymptotically, at least $40.3\%$ of the elements of an MSTD set must be non-Fibonacci numbers. This improves the lower bound of approximately $29.3\%$ obtained in the preceding proposition. However, obtaining a stronger bound does not necessarily mean that we have obtained the best possible bound.

\begin{question}\label{q:sharp}
Determine the smallest possible asymptotic proportion of non-Fibonacci numbers in MSTD sets, namely
$$\beta(\F)\ :=\ \inf_{(A_n)}\liminf_{n\to\infty}\frac{|A_n\setminus\F|}{|A_n|},$$
where the infimum is taken over all sequences of MSTD sets with $|A_n|\to\infty$. Is $\beta(\F)=1-\alpha_0$?
\end{question}

Our theorem establishes that $\beta(\F)\ge1-\alpha_0$, but we do not know whether equality holds. In particular,
we have not constructed a sequence of MSTD sets whose proportion of non-Fibonacci numbers approaches $1-\alpha_0$.

This distinction between establishing a bound and proving its sharpness is important in mathematics. It suggests
two natural directions for further research: either construct MSTD sets whose proportion of non-Fibonacci numbers approaches our lower bound, or discover additional properties of MSTD sets that allow us to improve the bound further.

Our investigation of relative discrepancy reveals that the proportion of Fibonacci numbers in an MSTD set cannot approach one as its cardinality tends to infinity. This naturally brings us back to the problem of absolute discrepancy. We have shown that three wildcards are adequate to obtain an MSTD set. However, if we allow exactly three wildcards, how many Fibonacci numbers can we include while preserving sum dominance?

\begin{question}\label{q:threewildcards}
What is the largest possible number of Fibonacci numbers in an MSTD set containing exactly three wildcards? More generally, for each integer $r\ge3$, determine
$$
M(r)\ :=\ \max\{|A\cap\F|: A\text{ is MSTD and }|A\setminus\F|=r\},
$$
whenever the collection of such sets is nonempty. How does $M(r)$ grow as $r\to\infty$?
\end{question}

\subsection{Beyond Fibonacci numbers} A useful habit in mathematical research is to revisit a successful proof and ask which properties of the objects under consideration are essential to the argument. For instance, the rapid-growth condition $u_j>u_{j-1}+u_{j-h}$, for some fixed positive integer $h$, already appears in the sufficient conditions for nonexistence of MSTD sets in \cite{ChuEtAl}. Our argument concerning distinct differences is closely related to this idea, but our goal here is different: we seek to understand what proportion of an MSTD set must lie outside a given sequence, even if the sequence itself contains some finite MSTD sets.

Recall that our investigation of absolute discrepancy relied heavily on specific identities among Fibonacci numbers and a finite exhaustive search. In contrast, our investigation of relative discrepancy is more amenable to generalization. In particular, the key in our elementary proof was that most pairs of Fibonacci numbers produce distinct positive differences.  It is therefore natural to ask whether our elementary bound extends to other rapidly growing sequences. This motivates the following definition.

\begin{definition}
A strictly increasing sequence of positive integers $(u_i)$ is \textit{lacunary} if
$$\liminf_{i\to\infty}\frac{u_{i+1}}{u_i}\ >\ 1.$$
\end{definition}

Intuitively, a lacunary sequence is one whose successive terms eventually grow by at least a fixed multiplicative
factor greater than one. The sequence of distinct positive Fibonacci numbers, for instance, is lacunary because the ratio of successive Fibonacci numbers converges to the golden ratio.

\begin{proposition}\label{thm:lacunary}
Let $S=\{u_i:i\ge1\}$ be the range of a lacunary sequence. For every sequence of MSTD sets
$(A_n)_{n=1}^\infty$ with $|A_n|\to\infty$,
$$\liminf_{n\to\infty}\frac{|A_n\setminus S|}{|A_n|} \ \ge\ 1-\frac{1}{\sqrt{2}}\ =\ 0.2928932\ldots.$$
\end{proposition}

Note that adding or removing finitely many elements from $S$ does not affect the limiting proportion under consideration. Indeed, if we change at most $N$ elements of $S$, then the proportion of elements of $A_n$ lying outside $S$ changes by at most $N/|A_n|$, which tends to zero as $|A_n|\to\infty$. By the definition of a lacunary sequence, there exists a constant $\lambda>1$ such that
$u_{i+1}\ge\lambda u_i$ for all sufficiently large $i$. By removing finitely many initial terms if necessary, we may therefore assume that
$$u_{i+1}\ \ge\ \lambda u_i$$
for every $i\ge1$. 

The following lemma generalizes the counting argument used in our proof of Proposition \ref{easy_bound}.

\begin{lemma}\label{lem:distinct}
For any nonempty finite set $B\subseteq S$ with $|B|=m$, we have
$$|B-B|\ \ge\ m^2-O(m),$$
where the constant implicit in the big-$O$ notation depends only on $\lambda$.
\end{lemma}

\begin{proof}
Recall that for Fibonacci numbers, differences arising from pairs of terms with nonconsecutive indices are distinct. We show that a similar property holds for lacunary sequences, provided that the indices are sufficiently far apart.

Since $\lambda>1$, we have $\lambda^{-h}\to 0$ as $h\to\infty$. Therefore, we can choose a positive integer $h$ such that $\lambda^{-h}\le 1 - \lambda^{-1}$. Suppose that $j-i\ge h$. By the growth condition,
$$u_j\ \ge\ \lambda^{j-i}u_i\ \ge\ \lambda^h u_i,$$
and hence,
$$u_i\ \le\ \lambda^{-h}u_j\ \le\ (1-\lambda^{-1})u_j.$$
It follows that
$$u_j\ >\ u_j-u_i\ \ge\ \lambda^{-1}u_j\ \ge\ u_{j-1}.$$
In other words, whenever $j-i\ge h$, the difference $u_j-u_i$ belongs to the interval $[u_{j-1},u_j)$. These intervals are pairwise disjoint for different values of $j$. Furthermore, for a fixed $j$, different values of $i$ give different values of $u_j-u_i$. Consequently, all differences arising from pairs of terms whose indices differ by at least $h$ are distinct.

Now consider the $m$ elements of $B$. There are $\binom{m}{2}$ unordered pairs of distinct elements. For each element $u_j\in B$, there are at most $h-1$ elements of $B$ whose indices are smaller than $j$ but differ from $j$ by less than $h$. Therefore, among the $\binom{m}{2}$ pairs, at most $(h-1)m$ have indices differing by less than $h$.

By our preceding observation, the remaining pairs produce distinct positive differences. Since each positive difference is accompanied by its negative, and since $0\in B-B$, we obtain
$$|B-B|\ \ge\ 2\left(\binom{m}{2}-(h-1)m\right)+1\ =\ m^2-(2h-1)m+1.$$
Since $h$ depends only on $\lambda$ and not on $B$, we conclude that
$$|B-B|\ \ge\ m^2-O(m),$$
as desired.
\end{proof}

With Lemma~\ref{lem:distinct} in hand, the proof of Proposition~\ref{thm:lacunary} is almost identical to our elementary proof for Fibonacci numbers and is omitted. 

We have thus discovered that our elementary bound is not a special property of Fibonacci numbers. Rather, it follows from the rapid growth of the sequence. This is an example of how revisiting a proof and identifying its essential ingredients can lead to a much more general result.

Having extended our elementary bound to lacunary sequences, we naturally wonder whether our improved bound can also be generalized. The answer is yes, and we leave the proof as an exercise for interested readers.

\begin{exercise}\label{ex:lacunary}
Let $S$ be the range of a lacunary sequence. Prove that
for every sequence of MSTD sets $(A_n)_{n=1}^\infty$
with $|A_n|\to\infty$,
$$\liminf_{n\to\infty}\frac{|A_n\setminus S|}{|A_n|}
\ \ge\ 1-\alpha_0\ =\ 0.403031716\ldots,$$
where $\alpha_0$ is the unique root in $(0,1)$ of
$\alpha^2(2-\alpha)=1/2$.
\end{exercise}

\appendix
\section{Compressing the Fibonacci indices}\label{app:certificate}

We use three parameters in the index compression argument: $L$ is an upper bound on the sum of the absolute values of the coefficients, $T$ is the threshold for the initial index, and $G$ is the threshold for the gaps between
successive indices.

\begin{proof}[Proof of Lemma \ref{lem:compress}]
Put $\varphi=(1+\sqrt5)/2$, $\psi=-1/\varphi$, and $P(X)=\sum_{\ell=1}^s c_\ell X^{i_\ell}$. By Binet's formula (\cite[Theorem 5.6]{Koshy}),
$$F_n\ =\ \frac{\varphi^n-\psi^n}{\sqrt{5}}.$$
We obtain
$$\sum_{\ell=1}^s c_\ell F_{i_\ell}\ =\ \sum_{\ell=1}^s c_\ell
    \frac{\varphi^{i_\ell}-\psi^{i_\ell}}{\sqrt{5}}\ =\ \frac{1}{\sqrt{5}}
    \left(
        \sum_{\ell=1}^s c_\ell\varphi^{i_\ell}
        -\sum_{\ell=1}^s c_\ell\psi^{i_\ell}
    \right)\ =\ \frac{P(\varphi)-P(\psi)}{\sqrt{5}}.$$
Consequently,
\begin{equation}\label{e30}\sum_{\ell=1}^s c_\ell F_{i_\ell}\ =\ 0\quad\Longleftrightarrow\quad P(\varphi)\ =\ P(\psi).\end{equation}

Suppose that all indices are at least $T$ and that $P(\varphi)=P(\psi)$. Since $\varphi^2=\varphi+1$, every nonnegative integer power of $\varphi$ can be expressed as an integer linear combination of $1$ and $\varphi$. Since $P$ has integer coefficients, we can write $P(\varphi)=a+b\varphi$, for some integers $a$ and $b$. Similarly, using $\psi^2=\psi+1$, we obtain $P(\psi)=a+b\psi$ with the same integers $a$ and $b$. It follows from $P(\varphi)=P(\psi)$ that $b(\varphi-\psi)=0$. Since $\varphi\ne\psi$, we have $b=0$, and hence,
$P(\varphi)=P(\psi)=a\in\mathbb{Z}$. On the other hand, since $|\psi|=\varphi^{-1}$ and
$i_\ell\ge T$ for every $\ell$, we have
$$|P(\psi)|\ \le\ \sum_{\ell=1}^s |c_\ell||\psi|^{i_\ell}\ =\ \sum_{\ell=1}^s |c_\ell|\varphi^{-i_\ell}\ \le\ \varphi^{-T}\sum_{\ell=1}^s |c_\ell|\ \le\ L\varphi^{-T}\ <\ 1.$$
The last inequality holds for both choices of $(L,T)$. Since $P(\psi)$ is an integer of absolute value strictly
less than one, we must have $P(\varphi)=P(\psi)=0$. Since $i_\ell\ge T$ for every $\ell$,  the preceding argument gives
\begin{equation}\label{e2}\sum_{\ell=1}^s c_\ell F_{i_\ell}\ =\ 0
    \quad\Longleftrightarrow\quad
    P(\varphi)\ =\ P(\psi)
    \quad\Longleftrightarrow\quad
    P(\varphi)\ =\ P(\psi)\ =\ 0.\end{equation}

Now suppose that we translate all indices by an integer $h$ such that $i_\ell+h\ge T$ for every $\ell$. Let
$$Q(X)\ :=\ \sum_{\ell=1}^s c_\ell X^{i_\ell+h}.$$
Since $Q(\varphi)=\varphi^h P(\varphi)$ and $Q(\psi)=\psi^h P(\psi)$, and neither $\varphi$ nor $\psi$ is zero, we obtain
\begin{equation}\label{e1}P(\varphi)\ =\ P(\psi)\ =\ 0\quad\Longleftrightarrow\quad Q(\varphi)\ =\ Q(\psi)\ =\ 0.\end{equation}
We can apply the same argument above to $Q$ to obtain
\begin{equation}\label{e3}\sum_{\ell=1}^s c_\ell F_{i_\ell+h}\ =\ 0
    \quad\Longleftrightarrow\quad
    Q(\varphi)\ =\ Q(\psi)
    \quad\Longleftrightarrow\quad
    Q(\varphi)\ =\ Q(\psi)\ =\ 0.\end{equation}
Combining \eqref{e2}, \eqref{e1}, and \eqref{e3} yields
\begin{equation}\label{e9}\sum_{\ell=1}^s c_\ell F_{i_\ell}\ =\ 0\quad\Longleftrightarrow\quad \sum_{\ell=1}^s c_\ell F_{i_\ell+h}\ =\ 0.\end{equation}
Thus, translating all indices by the same integer preserves the validity of a Fibonacci relation, provided that all
original and translated indices are at least $T$. In particular, whenever the initial index exceeds $T$, we can translate all indices downward so that the initial index becomes $T$.

We now return to the general setting of the lemma, where we assume only that
$$2\ \le\ i_1\ <\ i_2\ <\ \cdots\ <\ i_s.$$
In particular, some indices may be smaller than $T$. Our next goal is to show that large gaps between successive
indices can be shortened without affecting the validity of Fibonacci relations. The key observation is that if a sufficiently large gap separates the indices into two blocks, then the two blocks
must independently satisfy Fibonacci relations whenever the entire collection does.

\medskip
\noindent\textbf{Step 1:} Splitting the polynomial at a large gap. Suppose that there is a gap of size at least $G$ between two successive indices. More precisely, suppose that for some $r\in\{1,\ldots,s-1\}$, we have
$$i_r\ =\ n \quad\text{and}\quad i_{r+1}\ \ge\ n+G.$$
We split $P$ into two polynomials:
$$P_0(X)\ =\ \sum_{\ell=1}^r c_\ell X^{i_\ell}\quad\text{and}\quad P_1(X)\ =\ \sum_{\ell=r+1}^s c_\ell X^{i_\ell}.$$
Thus, $P=P_0+P_1$. All indices appearing in $P_0$ are at most $n$, whereas all indices appearing in $P_1$ are at least $n+G$. Since  $n+G > T$ for both choices of $(T,G)$ in the statement of the lemma, every index in the upper block exceeds $T$, even though this may not be true for the lower block.

Let
$$L_0\ =\ \sum_{\ell=1}^r |c_\ell|\quad\text{and}\quad L_1\ =\ \sum_{\ell=r+1}^s |c_\ell|.$$
By our hypothesis on the coefficients, $L_0+L_1\le L$. 

Suppose that
$$\sum_{\ell=1}^s c_\ell F_{i_\ell}\ =\ 0.$$
Our immediate goal is to show that the lower and upper blocks simultaneously give Fibonacci relations:
\begin{equation}\label{e8}\sum_{\ell=1}^r c_\ell F_{i_\ell}\ =\ 0\quad\text{and}\quad\sum_{\ell=r+1}^s c_\ell F_{i_\ell}\ =\ 0.\end{equation}
If $L_1=0$, then the upper-block relation holds trivially, and the original relation is precisely the lower-block
relation. Henceforth, assume that $L_1\ge 1$. To establish \eqref{e8}, it suffices to show that $P_1(\varphi)=P_1(\psi)=0$ thanks to \eqref{e2}. 

\medskip
\noindent\textbf{Step 2:} Obtaining a lower bound on $|P_1(\varphi)|$. Suppose, towards a contradiction, that
$P_1(\varphi)\ne0$. As explained earlier, there exist integers $a$ and $b$ such that
$$P_1(\varphi)\ =\ a+b\varphi \quad\text{and}\quad P_1(\psi)\ =\ a+b\psi.$$
Since $\varphi+\psi=1$ and $\varphi\psi=-1$, we have
$$P_1(\varphi)P_1(\psi)\ =\ (a+b\varphi)(a+b\psi)\ =\ a^2+ab(\varphi+\psi)+b^2\varphi\psi\ =\ a^2+ab-b^2\in\mathbb{Z}.$$
Furthermore, $P_1(\psi)\ne0$. Indeed, since $\psi$ is irrational, the equality $a+b\psi=0$ would imply $a=b=0$, contradicting our assumption that $P_1(\varphi)\ne0$. Therefore, $P_1(\varphi)P_1(\psi)$ is a nonzero integer, so its absolute value is at least one:
$$|P_1(\varphi)|\,|P_1(\psi)|\ \ge\ 1.$$

On the other hand, since $|\psi|=\varphi^{-1}$ and every index in the upper block is at least $n+G$, we have
\begin{align}\label{e4}
    |P_1(\psi)|
    \ =\ \left|\sum_{\ell=r+1}^s c_\ell\psi^{i_\ell}\right|\ \le\ \sum_{\ell=r+1}^s
        |c_\ell||\psi|^{i_\ell}&\ =\ \sum_{\ell=r+1}^s
        |c_\ell|\varphi^{-i_\ell}\nonumber\\
        &\ \le\ \varphi^{-n-G}
        \sum_{\ell=r+1}^s |c_\ell|\ =\ L_1\varphi^{-n-G}.
\end{align}

Combining these inequalities gives
$$1\ \le\ |P_1(\varphi)|\,|P_1(\psi)|\ \le\ |P_1(\varphi)|L_1\varphi^{-n-G}.$$
Since $L_1>0$, rearranging yields the desired lower bound:
\begin{equation}\label{eq:block-lower}
    |P_1(\varphi)|\ \ge\ \frac{\varphi^{n+G}}{L_1}.
\end{equation}

\medskip
\noindent\textbf{Step 3:} Obtaining an upper bound on $|P_1(\varphi)|$. We now use the original Fibonacci relation to obtain an upper bound on $|P_1(\varphi)|$. We then show that this upper bound is incompatible with the lower bound obtained in Step 2.

By \eqref{e30}, the original Fibonacci relation is equivalent to $P(\varphi)=P(\psi)$. Since $P=P_0+P_1$, this gives
$$P_0(\varphi)+P_1(\varphi)\ =\ P_0(\psi)+P_1(\psi).$$
Rearranging, we obtain
$$P_1(\varphi)\ =\ P_1(\psi)-\left(P_0(\varphi)-P_0(\psi)\right).$$
By the triangle inequality,
$$|P_1(\varphi)|\ \le\ |P_1(\psi)|+|P_0(\varphi)-P_0(\psi)|.$$
Applying Binet's formula to the lower block yields
\begin{align}\label{e5}
    |P_0(\varphi)-P_0(\psi)|\ =\ \left|\sum_{\ell=1}^r c_\ell(\varphi^{i_\ell}-\psi^{i_\ell})\right|&\ =\ \sqrt5\left|\sum_{\ell=1}^r
        c_\ell F_{i_\ell}\right|\nonumber\\
    &\ \le\ \sqrt5\sum_{\ell=1}^r|c_\ell|F_{i_\ell}\nonumber\\
    &\ \le\ \sqrt5 F_n\sum_{\ell=1}^r|c_\ell|\ =\ L_0\sqrt5 F_n.
\end{align}

Combining \eqref{e4} and \eqref{e5} gives
\begin{equation}\label{eq:block-upper}
    |P_1(\varphi)|\ \le\ L_1\varphi^{-n-G}+L_0\sqrt5 F_n.
\end{equation}

To compare \eqref{eq:block-lower} and \eqref{eq:block-upper}, we first obtain a convenient estimate for $\sqrt5 F_n/\varphi^n$. By Binet's formula and the identity
$\psi=-\varphi^{-1}$,
$$
    \frac{\sqrt5 F_n}{\varphi^n}\ =\ \frac{\varphi^n-\psi^n}{\varphi^n}\ =\ 1-\left(\frac{\psi}{\varphi}\right)^n\ =\ 1-(-1)^n\varphi^{-2n}.
$$
If $n$ is even, this expression becomes $1-\varphi^{-2n}<1$. If $n$ is odd, then $n\ge3$ because $n\ge2$. In this case, $1+\varphi^{-2n}\le1+\varphi^{-6}$. Thus, in either case,
$$\frac{\sqrt5 F_n}{\varphi^n}\ \le\ 1+\varphi^{-6}.$$

We are now ready to compare our lower and upper bounds on $|P_1(\varphi)|$. By \eqref{eq:block-lower} and
\eqref{eq:block-upper},
$$\frac{\varphi^{n+G}}{L_1}\ \le\ L_1\varphi^{-n-G}+L_0\sqrt5 F_n.$$
Multiplying both sides by $L_1/\varphi^n$ gives
\begin{align*}
    \varphi^G
    &\ \le\ L_1^2\varphi^{-2n-G}+L_0L_1\frac{\sqrt5 F_n}{\varphi^n}\\
    &\ \le\ L_1^2\varphi^{-4-G} +L_0L_1(1+\varphi^{-6}),
\end{align*}
where the last inequality follows from $n\ge2$ and our estimate for $\sqrt5 F_n/\varphi^n$. Since $L_0+L_1\le L$, we have $L_1^2\le L^2$. Moreover, since $(L_0-L_1)^2\ge0$, we have
$$4L_0L_1\ \le\ (L_0+L_1)^2\ \le\ L^2.$$
Consequently,
\begin{equation}\label{eq:gap-contradiction}
    \varphi^G\ \le\ L^2\varphi^{-4-G}+\frac{L^2}{4}(1+\varphi^{-6}).
\end{equation}
Notice that \eqref{eq:gap-contradiction} depends only on $L$ and $G$, not on the particular indices or coefficients in the original relation. For $(L,G)=(10,7)$, we have
$$\varphi^7\ >\ 29\quad\text{and}\quad 100\varphi^{-11}+25(1+\varphi^{-6})\ <\ 27.$$
For $(L,G)=(16,9)$, we have
$$\varphi^9\ >\ 76\quad\text{and}\quad 256\varphi^{-13}+64(1+\varphi^{-6})\ <\ 69.$$
Hence, \eqref{eq:gap-contradiction} is impossible for either choice of $(L,G)$.

This contradiction shows that our assumption $P_1(\varphi)\ne0$ must be false. Therefore, $P_1(\varphi)=0$. Recall that
$$P_1(\varphi)\ =\ a+b\varphi\quad\text{and}\quad P_1(\psi)\ =\ a+b\psi$$
for some integers $a$ and $b$. Since $\varphi$ is irrational, the equality $a+b\varphi=0$ implies $a=b=0$. Hence, $P_1(\psi)=0$ as well. By \eqref{e30}, $\sum_{\ell = r +1}^s c_\ell F_{i_\ell} = 0$.
Thus, the lower and upper blocks independently give Fibonacci relations, as desired.

We have therefore established that whenever a gap of size at least $G$ separates the indices into two blocks,
a Fibonacci relation holds if and only if both block sums vanish separately.

\medskip
\noindent\textbf{Step 4:} Shortening large gaps. We now use the splitting property established above, together with the translation property proved earlier, to show that any gap greater than $G$ can be shortened to exactly $G$.

Suppose that the gap between $i_r$ and $i_{r+1}$ is strictly greater than $G$. Write $h=i_{r+1}-i_r-G>0$. Thus, $h$ is the amount by which the gap exceeds $G$. To shorten this gap to exactly $G$, we leave the lower indices unchanged and subtract $h$ from every index in the upper block. All gaps within each block remain unchanged because all indices in the same block are translated by the same amount. The smallest translated index in the upper block is
$$i'_{r+1}\ =\ i_r+G\ >\ T.$$
Thus, both the original and translated upper indices exceed $T$. Consequently, the translation property \eqref{e9} guarantees that shortening any gap greater than $G$ to exactly $G$ preserves the validity of a Fibonacci relation.

\medskip
\noindent\textbf{Step 5:} Completing the index compression. Starting with the original indices $i_1,\ldots,i_s$, we apply Step 4 to every gap greater than $G$. Each application shortens one gap to exactly $G$ without changing any other gap or the initial index. After finitely many applications, the gap corresponding to $i_{\ell+1}-i_\ell$ becomes
$$\min(i_{\ell+1}-i_\ell,G).$$
Finally, if the initial index exceeds $T$, we translate all indices downward by the same amount so that the
initial index becomes $T$. Since all indices before and after this translation are at least $T$, the translation property established at the beginning of the proof guarantees that this operation also preserves the validity of the Fibonacci relation. If the initial index is already at most $T$, no such translation is necessary. The resulting initial index is therefore
$$j_1\ :=\ \min(i_1,T),$$
and the remaining indices are determined recursively by
$$j_{\ell+1}\ :=\ j_\ell+\min(i_{\ell+1}-i_\ell,G),\qquad 1\le\ell\le s-1.$$

Since every operation preserves the validity of the Fibonacci relation in both directions, we conclude that
$$\sum_{\ell=1}^s c_\ell F_{i_\ell}\ =\ 0\quad\Longleftrightarrow\quad\sum_{\ell=1}^s c_\ell F_{j_\ell}\ =\ 0.$$
This completes the proof.
\end{proof}

\section{Proofs of the two counting estimates}\label{twobounds}

In this appendix, we establish the two estimates \eqref{eq:mixed-first} and \eqref{eq:mixed-second} used in the proof of Theorem~\ref{thm:elementary}. Recall that $B$ is a finite set of positive Fibonacci numbers, $W$ is a finite set of integers containing no positive Fibonacci numbers, and
$$T_x\ =\ (x-B)\setminus(B-B)$$
for each $x\in W$. We write $m=|B|$ and $r=|W|$.

The two estimates address different obstacles in counting the new differences contributed by the wildcards. The first controls how many differences of the form $x-b$ already belong to $B-B$, while the second controls how often the new differences coincide.

\subsection{Proof of the first estimate}

Recall that our goal is to show that
$$\sum_{x\in W}|T_x|\ \ge\ rm-O(m+r).$$

\begin{proof}
Since $|x-B|=|B|=m$, we have
$$|T_x|\ =\ m-|(x-B)\cap(B-B)|.$$
Summing over all $x\in W$, we obtain
$$\sum_{x\in W}|T_x|\ =\ rm-\sum_{x\in W}|(x-B)\cap(B-B)|.$$
Therefore, it suffices to show that
$$\sum_{x\in W}|(x-B)\cap(B-B)|\ =\ O(m+r).$$

Suppose that a difference $x-a$, where $x\in W$ and $a\in B$, already belongs to $B-B$. Then there exist $b,c\in B$ such that
$$x-a\ =\ b-c,$$
or equivalently,
$$x\ =\ a+b-c.$$
Thus, it suffices to show that the number of ordered triples $(a,b,c)\in B^3$ satisfying $a+b-c\in W$
is $O(m+r)$.

Before counting these triples, we make three remarks about the growth of Fibonacci numbers. First,
successive distinct positive Fibonacci numbers satisfy
$$f_{i+1}\ \ge\ \frac32 f_i.$$
Indeed, for $i\ge3$, we have $f_i=f_{i-1}+f_{i-2}\le2f_{i-1}$, and hence
$$f_{i+1}\ =\ f_i+f_{i-1}\ \ge\ f_i+\frac12 f_i \ =\ \frac32 f_i.$$
The inequality also holds for $i=1$ and $i = 2$, since $(f_1, f_2, f_3) =(1, 2, 3)$.
Second, for any fixed constant $C\ge1$, the interval $[t,Ct]$, where $t>0$, contains only a bounded number of Fibonacci numbers, independently of $t$. Indeed, if this interval contains $q$ Fibonacci numbers, then
$$\left(\frac32\right)^{q-1}t\ \le\ Ct,$$
which implies that
\begin{equation}\label{e15}q\ \le\ 1+\frac{\log C}{\log(3/2)}.\end{equation}
Third, if $u$ and $v$ are distinct positive Fibonacci numbers with $u>v$, then $v\le 2u/3$. Consequently,
\begin{equation}\label{e13}u-v\ \ge\ \frac13u.\end{equation}

Now consider an ordered triple $(a,b,c)\in B^3$ satisfying $x=a+b-c\in W$. Let $M=\max\{a,b,c\}$. We divide our argument into two cases, depending on how large $M$ is relative to $|x|$.

\medskip
\noindent\textbf{Case 1:} $M\le6|x|$. By the triangle inequality,
$$|x|\ =\ |a+b-c|\ \le\ a+b+c\ \le\ 3M.$$
Combining this inequality with our assumption, we obtain
$$\frac{|x|}{3}\ \le\ M\ \le\ 6|x|.$$
Notice that $x\ne0$ in this case, since $M>0$. For each fixed $x$, the ratio of the endpoints of this interval is $18$. By our second observation, there are only a bounded number of possible values for $M$,
independently of $x$.

Once we choose $M$ and specify whether it is $a$, $b$, or $c$, the equation $x=a+b-c$ determines either the sum or the difference of the remaining two Fibonacci numbers. More precisely,
\begin{align*}
    M\ =\ a&\quad\Longrightarrow\quad b-c\ =\ x-M,\\
    M\ =\ b&\quad\Longrightarrow\quad a-c\ =\ x-M,\\
    M\ =\ c&\quad\Longrightarrow\quad a+b\ =\ x+M.
\end{align*}
Notice that $x-M\ne0$, because $M$ is a positive Fibonacci number whereas $x\in W$. Recall from Lemmas~\ref{lem:coincidences} and~\ref{lem:diff-coincidences} that the number of representations of an integer as a sum of two positive Fibonacci numbers, or of a nonzero integer as a difference of two positive Fibonacci numbers, is
bounded by an absolute constant. Therefore, for each fixed $x$, there are only a bounded number of possible triples $(a,b,c)$ in this case. Since there are $r$ possible values of $x$, Case 1 contributes $O(r)$ triples.

\medskip
\noindent\textbf{Case 2:} $M>6|x|$. By interchanging $a$ and $b$ if necessary, we may assume that $a\ge b$. It suffices to count triples satisfying this additional condition, since the total number of triples is at most twice the number of such triples. Notice that $a\ne c$, since otherwise $x=b$ would be a positive Fibonacci number, contradicting $x\in W$. Since $a\ge b$, we have $M=\max\{a,c\}$.
By \eqref{e13},
$$|a-c|\ \ge\ \frac{M}{3}.$$
We claim that $a\neq M$. Otherwise, if $a=M$,
$$x\ =\ a-c+b\ >\ a-c\ \ge\ \frac{M}{3},$$
contradicting $|x|<M/6$.  Moreover, using the equation $x=a-c+b$ and the reverse triangle inequality, we obtain
$$b\ =\ |x-(a-c)|\ \ge\ |a-c|-|x|\ >\ \frac{M}{3}-\frac{M}{6}\ =\ \frac{M}{6}.$$
Therefore, 
$$M \ =\  c\ >\ a\ \ge\  b\ >\ \frac{M}{6},$$
and all three Fibonacci numbers $a,b,c$ belong to the interval
$$\left[\frac{M}{6},M\right].$$
By our second observation, this interval contains only a bounded number of Fibonacci numbers, independently
of $M$. Consequently, for each fixed $M$, there are only a bounded number of possible triples $(a,b,c)$. Since
$M\in B$, there are at most $m$ possible values of $M$. Thus, Case 2 contributes $O(m)$ triples.

Combining the two cases, we conclude that the total number of ordered triples $(a,b,c)\in B^3$ satisfying
$a+b-c\in W$ is $O(m+r)$. 
\end{proof}

\subsection{Proof of the second estimate}

Recall that our goal is to show that
$$\sum_{x,y\in W}|T_x\cap T_y|\ \le\ rm+r(r-1)+O(r^{3/2}).$$

\begin{proof}
We first separate the terms with $x=y$ from those
with $x\ne y$:
$$\sum_{x,y\in W}|T_x\cap T_y|\ =\ \sum_{x\in W}|T_x|+\sum_{\substack{x,y\in W\\x\ne y}}
        |T_x\cap T_y|.$$
Since $|T_x|\le m$ for each $x\in W$, we have
$$\sum_{x\in W}|T_x|\ \le\ rm.$$
It remains to estimate the second sum.

Suppose that $x\ne y$ and $d\in T_x\cap T_y$. By the definition of $T_x$ and $T_y$, there exist $a,b\in B$ such that
$$d\ =\ x-a\ =\ y-b.$$
Rearranging this equation gives
$$x-y\ =\ a-b.$$
Thus, every element of $T_x\cap T_y$ gives rise to a representation of $x-y$ as a difference of two positive Fibonacci numbers. Moreover, different values of $d$ give different representations, since $a=x-d$ and $b=y-d$. By Lemma~\ref{lem:diff-coincidences}, we obtain
$$|T_x\cap T_y|\ \le\ \begin{cases}
        1, & \text{if } |x-y|\notin\F,\\
        3, & \text{if } |x-y|\in\F.
    \end{cases}$$
There are exactly $r(r-1)$ ordered pairs $(x,y)$ of distinct elements of $W$. If every such pair contributed at most one element to the intersection $T_x\cap T_y$, then we would immediately obtain
$$\sum_{\substack{x,y\in W\\x\ne y}}|T_x\cap T_y|\ \le\ r(r-1).$$
Unfortunately, pairs $(x,y)$ for which $|x-y|\in\F$ may contribute more than one element. We call such
pairs exceptional pairs. We will show that there are only $O(r^{3/2})$ exceptional pairs. To do so, we introduce an elementary graph-theoretic argument.

Construct a graph $G$ whose vertices are the elements of $W$. Two distinct vertices $x$ and $y$ are connected by an edge precisely when $|x-y|\in\F$. Thus, counting the unordered exceptional pairs is equivalent to counting the number of edges in $G$. We first show that any two distinct vertices have only a bounded number of common neighbors. A common
neighbor of $x$ and $y$ is a vertex $z$ that is connected to both $x$ and $y$.

Fix two distinct vertices $x$ and $y$, and suppose that $z$ is a common neighbor. By the definition of
our graph, both $|x-z|$ and $|y-z|$ are positive Fibonacci numbers. If $z$ lies between $x$ and $y$, then
$$|x-y|\ =\ |x-z|+|y-z|.$$
Otherwise,
$$|x-y|\ =\ \left||x-z|-|y-z|\right|.$$
In either case, a common neighbor $z$ gives rise to a representation of $|x-y|$ as either a sum or a
difference of two positive Fibonacci numbers. By Lemmas~\ref{lem:coincidences} and~\ref{lem:diff-coincidences}, there are only a bounded number of such representations. Furthermore, each representation gives only a bounded number of possible values for $z$. Indeed, once the distance $|x-z|$ is specified, there are at most two possible
values for $z$, one on either side of $x$. Therefore, there exists an absolute constant $C>0$ such that any two distinct vertices in $G$ have at most $C$ common neighbors.

For each vertex $z\in W$, let $\deg(z)$ denote its degree, that is, the number of vertices connected to $z$. Since $z$ has $\deg(z)$ neighbors, there are exactly $\binom{\deg(z)}{2}$ unordered pairs of distinct vertices for which $z$ is a common neighbor. We now count these pairs over all possible choices of the common neighbor $z$. Since there are $\binom{r}{2}$ unordered pairs of distinct vertices, and since each pair has at most $C$ common neighbors,
we obtain
$$\sum_{z\in W}\binom{\deg(z)}{2}\ \le\ C\binom{r}{2}.$$
Expanding the binomial coefficients and multiplying both sides by two gives
$$\sum_{z\in W}\left(\deg(z)^2-\deg(z)\right)\ \le\ Cr(r-1).$$
Rearranging, we obtain
$$\sum_{z\in W}\deg(z)^2\ \le\ Cr(r-1)+\sum_{z\in W}\deg(z).$$
Since each vertex can have at most $r-1$ neighbors,
$$\sum_{z\in W}\deg(z)\ \le\ r(r-1).$$
Consequently,
$$\sum_{z\in W}\deg(z)^2\ \le\ (C+1)r(r-1).$$
Applying the Cauchy--Schwarz inequality, we obtain
\begin{align*}
    \left(\sum_{z\in W}\deg(z)\right)^2 &\ \le\ \left(\sum_{z\in W}1^2\right)\left(\sum_{z\in W}\deg(z)^2\right)\\
    &\ \le\ r(C+1)r(r-1)\ \le\ (C+1)r^3.
\end{align*}
Taking square roots gives
\[
    \sum_{z\in W}\deg(z)
    \le\sqrt{C+1}\,r^{3/2}.
\]
Notice that each edge is counted exactly twice in the sum of the degrees, once for each of its endpoints. Hence, the number of edges in $G$ is $O(r^{3/2})$.

Returning to our original counting problem, we have shown that among the $r(r-1)$ ordered pairs $(x,y)$ with $x\ne y$, only $O(r^{3/2})$ are exceptional. Each nonexceptional pair contributes at most one element to $T_x\cap T_y$, while each exceptional pair contributes at most three. Therefore,
$$\sum_{\substack{x,y\in W\\x\ne y}}|T_x\cap T_y|\ \le\ r(r-1)+O(r^{3/2}).$$
Adding the contribution from the pairs with $x=y$, we conclude that
$$\sum_{x,y\in W}|T_x\cap T_y|\ \le\ rm+r(r-1)+O(r^{3/2}),$$
which establishes \eqref{eq:mixed-second}.
\end{proof}

\end{document}